%% file: main.tex
\documentclass[a4paper,reqno,11pt]{amsart}
\usepackage[a4paper,margin=2.5cm]{geometry}
\usepackage[T1]{fontenc}
\usepackage[utf8]{inputenc}
\usepackage[english]{babel}
\usepackage{amssymb,amsmath,amsthm,mathtools}
\usepackage[dvipsnames,svgnames,table]{xcolor}
\usepackage{graphicx}
\usepackage{caption,subcaption}
\usepackage{lmodern}
\usepackage[foot]{amsaddr}
\usepackage[shortlabels]{enumitem}
\usepackage[unicode=true]{hyperref}
\usepackage[capitalise, noabbrev]{cleveref}
\usepackage{thmtools, thm-restate}
\usepackage{comment}
\usepackage{mdframed}
\usepackage{algorithmicx}
\usepackage[noend]{algpseudocode}

\input{style.macros}

\input{style.settings}

\DeclareMathOperator{\pn}{pn}

\hypersetup{ 
    colorlinks,
    linkcolor={RoyalBlue},
    citecolor={RubineRed},
    urlcolor={blue!80!black},
    pdftitle={Longest paths in graphs can be split in half}
}

\begin{document}
\title{Longest paths in graphs can be split in half}


\author[J.~Hodor]{J\k{e}drzej Hodor}
\address[J.~Hodor]{Theoretical Computer Science Department,
Faculty of Mathematics and Computer Science and Doctoral School of Exact and Natural Sciences, Jagiellonian University, Krak\'ow, Poland}
\email{\href{mailto:jedrzej.hodor@gmail.com}{jedrzej.hodor@gmail.com}}

\author[M.~Milani\v{c}]{Martin Milani\v{c}}
\address[M.~Milani\v{c}]{FAMNIT and IAM, University of Primorska, Koper, Slovenia}
\email{\href{mailto:martin.milanic@upr.si}{martin.milanic@upr.si}}

\thanks{The research of J.\ Hodor was supported by a Polish Ministry of Education and Science grant (Perły Nauki; PN/01/0265/2022).
The research of M.~Milani\v{c} was supported in part by the Slovenian Research and Innovation Agency (I0-0035, research programs P1-0285 and research projects J1-60012, J1-70035, J1-70046, and N1-0370).
}

\begin{abstract}
The path number of a graph is the maximum number of vertices in a path. 
We prove that every graph with path number $q$ admits a vertex partition into two sets, each inducing a subgraph with path number at most $\ceil{q/2}$. 
This can be seen as a balanced case of the Path Partition Conjecture.
The proof was found by OpenAI's GPT-6.2 Sol.
\end{abstract}

\maketitle

\section{Introduction}\label{sec:introduction}

All graphs in this paper are finite, simple, and undirected. 
The \defin{path number} of a graph $G$, denoted by \defin{$\pn(G)$}, is the maximum number of vertices in a path in $G$.\footnote{Another term for path number often used in the literature is \defin{detour order} denoted by \defin{$\tau$}.}
We set $\pn(G)=0$ if $G$ has no vertices.

\begin{theorem}\label{thm:balanced}
Let $G$ be a graph and let $q = \pn(G)$.
Then, there exist two disjoint sets $A_1$ and $A_2$ with $V(G) = A_1 \cup A_2$ such that $\pn(G[A_i]) \leq \ceil{q/2}$ for each $i \in \{1,2\}$.
\end{theorem}

The family of complete graphs shows that the bound in \Cref{thm:balanced} is best possible.
We give a self-contained proof.
While the proof uses several ideas already present in the literature, the proofs of all external statements that we need are very short.
Therefore, to make the paper self-contained, we reprove all facts that we need, attributing them accordingly.

Prior to this work, given a graph $G$ with path number $q$, the best-known upper bound on the minimum value of the maximum path number of the subgraph induced by a part, over all partitions of $V(G)$ into two parts, was $\ceil{3q/5}$.
This follows from a result of Dunbar, Frick, and Bullock \cite[Theorem~2.1]{DFB04}.
A simple argument of Broere, Dorfling, Dunbar, and Frick~\cite[Corollary~3.3]{BDDF98} gives a bound of $\ceil{2q/3}$.
As a warm-up, we recall how to construct a partition that gives such a bound in the case when $q$ is divisible by $3$.
In a connected graph $G$, fix a path $P$ on $2q/3$ vertices; then, partition the vertices according to the parity of the distance from $V(P)$ in~$G$.
It is an easy exercise to verify that this partition satisfies the required conditions.

\Cref{thm:balanced} can be seen as the resolution of the balanced case of the so-called Path Partition Conjecture, which we briefly discuss now.
For a graph $G$ and positive integers $a$ and $b$, an \defin{$(a,b)$-partition} of $G$ is a pair $(A,B)$ of disjoint sets with $V(G) = A \cup B$ such that $\pn(G[A])\le a$ and $\pn(G[B])\le b$. 

\begin{ppc}
    For every graph $G$ and all positive integers $a$ and $b$ with $\pn(G)\le a+b$, the graph $G$ has an $(a,b)$-partition. 
\end{ppc}

According to Frick \cite[Section~1]{Fri13}, Lov\'asz and Mih\'ok formulated the conjecture during a discussion in Szeged in 1981. 
It first appeared in print in the 1983 paper of Laborde, Payan, and Xuong~\cite{LPX83}.
The conjecture is known to hold for some special cases.
One line of research focuses on restricting the problem to certain special classes of graphs; we list some of them below.
The conjecture holds for connected weakly pancyclic graphs (i.e.\ connected graphs that have a cycle of every order between those of a shortest and a longest cycle)~\cite[Theorem~3.4]{DFB04}, including connected chordal graphs with a cycle and maximal planar graphs on at least three vertices~\cite{FD18}; for planar graphs of girth at least five~\cite[Theorem~1]{GZ07}; for graphs where $|V(G)|-\pn(G)$ is small~\cite[Theorem~2.3 and Corollary~2.7]{FS05}; for $K_{1,3}$-free graphs~\cite[Theorem~3.4]{DF07}; and for $P_5$-free graphs~\cite{P5-free}.
Another line of research focuses on special values of $a$ and $b$.
The conjecture holds when $\min(a,b)\le 9$ \cite{dWDFO24,dWF26}, and when $a$ and $b$ satisfy certain conditions dependent on the girth and circumference of the graph~\cite{DFB04,HW10}.
See also a survey of Frick and Dunbar~\cite{FD18}.
The digraph analogue of the Path Partition Conjecture~\cite{zbMATH05064148} was recently disproved by Ai, Wang, and Zhao~\cite{ai2026counterexamples}; although balanced directed cases are still open.

\cref{thm:balanced} is a consequence of the following slightly more technical (and stronger) statement.

\begin{restatable}{theorem}{maintheorem}\label{thm:technical}
For all nonnegative integers $a$ and $b$ with $a\le b\le a+2$, every graph $G$ with ${\pn(G)\le a+b}$ has an $(a,b)$-partition.
\end{restatable}

Indeed, applying \cref{thm:technical} with $a=b=\ceil{\pn(G)/2}$ gives sets $A_1$ and $A_2$ as required by \cref{thm:balanced}.

Briefly, the proof overview is as follows.
If $G$ contains a cycle of order $b$ or $b-2$, we use distance layers from the cycle to construct the partition.
    Otherwise, we use distance layers from a vertex of $G$.
    If one layer contains a path of order $a+1$, replacing one edge of this path with a path in a breadth-first search tree yields a longest path in $G$.
    We use the neighbors of its endpoints to find a cycle that gives the partition.

\section{Preliminaries}

We allow empty parts in partitions.
The \defin{order} of a path or a cycle in a graph is its number of vertices, and its \defin{length} is its number of edges.
A subgraph $H$ of a graph $G$ is a \defin{spanning} subgraph if $V(H) = V(G)$.

Let $G$ be a connected graph.
The \defin{distance} between two vertices $u$ and $v$ of $G$ is the minimum length of a path with endpoints $u$ and $v$ in $G$, denoted \defin{$\dist_G(u,v)$}. 
Let $S\subseteq V(G)$ be nonempty. 
The \defin{distance} from $v \in V(G)$ to $S$ is the minimum length of a path between $v$ and a vertex in $S$. 
For each nonnegative integer $d$, let \defin{$L_d(S)$} be the set of vertices at distance $d$ from $S$. 
We call $L_d(S)$ the $d$th \defin{layer} with respect to $S$ in $G$. 
When $S = \{s\}$, we abbreviate $L_d(\{s\})$ to $L_d(s)$.
For a vertex $v \in V(G)$, the \defin{depth} of $v$ with respect to $S$ in $G$ is the unique integer $d$ such that $v \in L_d(S)$.
We refer to a layer $L_d(S)$ as \defin{positive}, \defin{odd}, or \defin{even} if $d$ is positive, odd, or even, respectively.
Since adjacent vertices have distances from $S$ that differ by at most one, partitioning $V(G)$ according to the parity of the depth with respect to $S$ in $G$ confines every path in either part to a subgraph of $G$ induced by a single layer.

A tree $T$ rooted in $s \in V(G)$ is a \defin{BFS-tree} of $G$ if $T$ is a spanning subgraph of $G$, and the parent of each vertex $v \in V(G) \setminus \{s\}$ has depth with respect to $\{s\}$ in $G$ one less than that of $v$.
With a BFS-tree $T$ of $G$ fixed, we abbreviate the \q{depth of a vertex with respect to $\{s\}$ in $G$} to \q{depth of a vertex in $T$}.
Note that in a BFS-tree $T$ of $G$, if two vertices $x$ and $y$ have the same depth, then $\dist_T(x,y)$ is even.
The following is a well-known ultrametric inequality for rooted trees (see e.g.~\cite[Lemma~7.2.4]{SS03}) and its consequence.

\begin{longobservation}\label{obs:ultrametric}
    Let $G$ be a connected graph and let $T$ be a BFS-tree of $G$.
    Then, for all $x,y,z \in V(G)$ with the same depth in $T$, we have
 \[\dist_T(x,y)\le\max\{\dist_T(x,z),\dist_T(z,y)\}.\]
    In particular, if $H$ is a connected graph with at least two vertices such that $V(H)\subseteq V(G)$ and all vertices of $H$ have the same depth in $T$, then there exists an edge $uv \in E(H)$ such that
    \[\dist_T(u,v) = \max_{x,y \in V(H)}\dist_T(x,y).\]
\end{longobservation}

\begin{proof}
Let $x,y,z \in V(G)$ be vertices of the same depth $d$ in $T$.
For the first inequality, note that if $D=\max\{\dist_T(x,z),\dist_T(z,y)\}$, then the ancestors of $x$ and $y$ at depth $d-D/2$ both equal the ancestor of $z$ at that depth. 
Hence, $\dist_T(x,y)\le D$.

For the second part, given $H$ as in the statement, let $M= \max_{x,y \in V(H)}\dist_T(x,y)$ and pick ${u,v \in V(H)}$ such that $\dist_T(u,v) = M$ with $\dist_H(u,v)$ minimal.
Since $H$ has at least two vertices, $M$ is positive and, hence, $u\neq v$.
If $uv \notin E(H)$, then for any $w$ in the interior of a shortest path connecting $u$ and $v$ in $H$, we have $M =\dist_T(u,v)\le\max\{\dist_T(u,w),\dist_T(w,v)\} \leq M$.
However, this contradicts the minimality of $\dist_H(u,v)$ and completes the proof.
\end{proof}

We underline the following two straightforward facts that are implicitly used in the proofs.

\begin{longobservation}
Let $G$ be a connected graph with a fixed BFS-tree $T$ rooted at $s \in V(G)$.
Let $Q=v_0\ldots v_m$ be a path contained in a single positive layer with respect to $\{s\}$ in $G$.
Then:
\begin{enumerate}
    \item 
For all indices $0\le i<j\le m$, the path in $T$ between $v_i$ and $v_j$ and the subpath $v_i\ldots v_j$ of $Q$ form a cycle of order $j-i+\dist_T(v_i,v_j)$. 
      \item For each $i\in\{0,\ldots,m-1\}$, by replacing the edge $v_i v_{i+1}$ of $Q$ with the path in $T$ between $v_i$ and $v_{i+1}$, one obtains a path in $G$ of order $m+\dist_T(v_i,v_{i+1})$.
\end{enumerate}
\end{longobservation}

Recall that de Wet and Frick~\cite{dWF26}, building on the work of de Wet, Dunbar, Frick, and Oellermann~\cite{dWDFO24}, proved that for all positive integers $a$ and $b$ with $\min\{a,b\} \leq 9$, every graph $G$ with $\pn(G) \leq a+b$ admits an $(a,b)$-partition.
We could use their result as a black box to avoid considering small values of $a$ and $b$ in the proof of \cref{thm:technical}; however, for completeness, we prefer to recall a simple folklore proof for the case $\min\{a,b\} \leq 2$.

\begin{observation}\label{obs:base-cases}
    For all nonnegative integers $a$ and $b$ with $\min\{a,b\} \leq 2$, every graph $G$ with $\pn(G) \leq a+b$ admits an $(a,b)$-partition.
\end{observation}
\begin{proof}
    When $a = 0$, the statement is trivial.
    Thus, we assume $a > 0$.
    Without loss of generality, assume that $a\leq b$.
    If $a=1$, let $A$ be a maximal independent set in $G$.
    If $a=2$, choose an inclusion-wise maximal induced matching $M$ in $G$.
    Let $A$ consist of $V(M)$ and all vertices outside $V(M)$ with no neighbor in $V(M)$.
    The vertices in $A\setminus V(M)$ form an independent set, since any edge between two of them could be added to $M$.
    In both cases $\pn(G[A])\leq a$.

    Let $B=V(G)\setminus A$ and let $P$ be a path in $G[B]$ with an endpoint $x$.
    If $a=1$, then $x$ has a neighbor in $A$ by maximality.
    If $a=2$, then $x$ has a neighbor in $V(M)$, which is an endpoint of an edge in $M$.
    In either case, $P$ can be extended from $x$ by $a$ vertices of $A$.
    Since $\pn(G)\leq a+b$, it follows that $\pn(G[B])\leq b$.
    \end{proof}

Next, we recall and reprove two known observations.
The first one follows similar arguments as those used by Broere, Dorfling, Dunbar, and Frick in the proof of~\cite[Theorem~3.7]{BDDF98}.

\begin{observation} \label{obs:cycle-layers}
    For every cycle $C$ of order $c$ in a connected graph $G$ and every positive integer $d$ such that $L_d(V(C)) \neq \emptyset$,
    \begin{equation*}
    \pn\bigl(G[L_d(V(C))]\bigr) \le \pn(G)-c-d+1.
    \end{equation*}
\end{observation}
\begin{proof}
    Let $P$ be a longest path in $G[L_d(V(C))]$.
    Let $x$ be one of the endpoints of $P$ and let $Q$ be a path of order $d+1$ from $x$ to a vertex of $V(C)$.
    Then, the union of $P$, $Q$, and $C$ contains a path of order $\pn(G[L_d(V(C))])+d+c-1$ in~$G$.
    The inequality follows.
\end{proof}

A vertex of a cycle $C$ in a graph $G$ is an \defin{attachment vertex} of $C$ if it has a neighbor in $V(G)\setminus V(C)$. 
The next observation is identical to the cited one \cite[Theorem~2.4]{DF07}, except that the assumption $\pn(G) = a+b$ is relaxed to $\pn(G)\le a+b$.
This does not change the proof.

\begin{observation}[{Dunbar and Frick \cite[Theorem~2.4]{DF07}}]\label{lem:attachment}
Let $a$ and $b$ be positive integers with $a\le b$, and let $G$ be a connected graph with $\pn(G)\le a+b$ that contains a cycle of order at least $b$ with at most $b$ attachment vertices.
Then, $G$ has an $(a,b)$-partition.
In particular, if $G$ contains a cycle of order $b$, then it admits an $(a,b)$-partition.
\end{observation}

\begin{proof}
Let $C$ be a cycle of order at least $b$ with at most $b$ attachment vertices, and let $c$ be its actual order. 
Choose a set $U\subseteq V(C)$ of size $b$ containing all attachment vertices of $C$. 
Let
\[A = (V(C) \setminus U) \cup \bigcup_{d > 0 \text{ odd}}L_d(V(C)) \qquad \text{and}  \qquad B = U \cup \bigcup_{d > 0 \text{ even}}L_d(V(C)).\]
We claim that $(A,B)$ is an $(a,b)$-partition of $G$.
Every neighbor outside $C$ of a vertex in $U$ is in $L_1(V(C))$, while the vertices in $V(C)\setminus U$ have no neighbors outside $C$. 
Thus, all the vertices of each path in $G[A]$ or $G[B]$ lie either in a single positive layer with respect to $V(C)$ in $G$, or in $U$, or in $V(C) \setminus U$. 
By \cref{obs:cycle-layers}, every path in a positive layer has order at most $a+b-c\le a$. 
Additionally, $|U| = b$ and $|V(C) \setminus U| \leq c - b \leq a$.
Hence, $(A,B)$ is indeed an $(a,b)$-partition of~$G$.
\end{proof}

\section{Proof}

We now have everything ready to prove our main result, which we now restate.

\maintheorem*

\begin{proof}
\setcounter{claim}{0}
\renewcommand{\theclaim}{\getrefnumber{thm:technical}.\arabic{claim}}
    Fix nonnegative integers $a$ and $b$ with $a\le b\le a+2$ and let $G$ be a graph with $\pn(G)\le a+b$. 
    It suffices to partition each connected component, so without loss of generality, we assume that $G$ is connected.
    We also assume that $G$ has at least one vertex, as otherwise the assertion trivially follows.
    By \cref{obs:base-cases}, we may also assume that $a\geq 3$.
    Furthermore, by \cref{lem:attachment}, we assume that $G$ has no cycle of order $b$.

    \begin{claim}\label{claim:b-2}
        If $G$ has a cycle of order $b-2$, then $G$ admits an $(a,b)$-partition.
    \end{claim}
    \begin{proofclaim}
        Let $C$ be a cycle of order $b-2$ in $G$ and fix a cyclic order $c_0,\ldots,c_{b-3}$ of the vertices of $C$.
        Since every cycle is of order at least $3$, we have $b\geq 5$.
        We study path numbers of the subgraphs of $G$ induced by layers with respect to $V(C)$ in $G$.

  \begin{figure}[tp]
      \centering
      \includegraphics{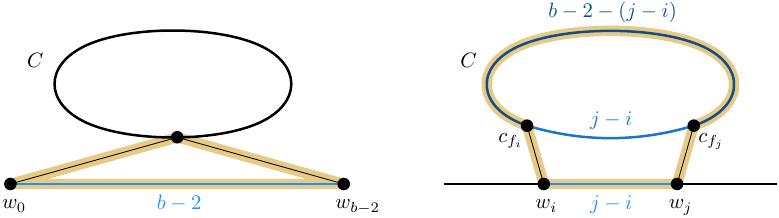}
      \caption{
      An illustration of the part of the proof of \cref{claim:b-2} where we show that $\pn(G[L_1(V(C))]) \leq b-2$; on the left for the case where $j - i = b-2$, and on the right for the case where $j-i < b-2$.
      The labels on the paths give their lengths. In each panel, the highlighted paths and edges form a cycle of order $b$, contradicting the assumption. Throughout the figures, thick segments represent paths, and thin segments represent individual edges.
      }
      \label{fig:no-b-2-cycle-1}
    \end{figure}

        We first show that $\pn(G[L_1(V(C))])\le a$.
        It suffices to show that ${\pn(G[L_1(V(C))])\le b-2}$. 
        Suppose for a contradiction that $G[L_1(V(C))]$ contains a path $w_0\ldots w_{b-2}$. 
        For each $i\in\{0,\ldots,b-2\}$, choose $f_i\in\{0,\ldots,b-3\}$ such that $w_i$ is adjacent to $c_{f_i}$. 
        Then, there exist indices $0\le i<j\le b-2$ such that $f_i-i\equiv f_j-j\pmod{b-2}$, since there are $b-1$ indices and only $b-2$ residue classes. 
        We consider two cases depending on the value of $j-i$ and show that both contradict the absence of a cycle of order $b$. 
        The proof is illustrated in \cref{fig:no-b-2-cycle-1}.
        If $j-i=b-2$, then $(i,j) = (0,b-2)$ and $c_{f_0}=c_{f_{b-2}}$, and the path  $w_0\ldots w_{b-2}$ together with the two edges  $w_{b-2}c_{f_{b-2}}$ and $c_{f_0}w_0$ forms a cycle of order $b$.
        Assume now that $j-i<b-2$.
        Since $f_j-f_i\equiv j-i\pmod{b-2}$, one of the paths from $c_{f_i}$ to $c_{f_j}$ in $C$ has length $j-i$ and the other one $b-2-(j-i)$.
        The latter path together with the subpath $w_i\ldots w_j$ and the two edges $c_{f_i}w_i$ and $w_jc_{f_j}$ forms a cycle of order $b$.
        Hence, $\pn(G[L_1(V(C))])\le b-2\le a$, as desired.
        
        We have $|L_0(V(C))|=|V(C)|=b-2\le a$. 
        For every integer $d\ge 2$ with $L_d(V(C))\ne\emptyset$, \cref{obs:cycle-layers} gives $\pn(G[L_d(V(C))])\le a+b-(b-2)-d+1=a+3-d$. 
        Summarizing,
        \begin{align*}
            \pn(G[L_0(V(C))]) &= b-2 \leq a &&\text{and} \\
            \pn(G[L_2(V(C))]) &\leq a+1 &&\text{and} \\
            \pn(G[L_d(V(C))]) &\leq a &&\text{for every positive integer $d \neq 2$.}
        \end{align*}

        Let $A$ be the union of all odd layers with respect to $V(C)$ in $G$, and let $B$ be the union of all even layers with respect to $V(C)$ in $G$. 
        If $a<b$, then $(A,B)$ is an $(a,b)$-partition of $G$.
        Thus, we may assume that $a=b$.
        The next part of the proof is illustrated in \cref{fig:no-b-2-cycle-2}.
        Since the partition above works in this case as well if $\pn(G[L_2(V(C))])\le a$, we may also assume without loss of generality that $G[L_2(V(C))]$ contains a path of order $a+1$.
        Let $P$ be such a path, and let $x$ and $y$ be the endpoints of $P$.
        Let $z \in L_1(V(C))$ be a neighbor of $x$ in $G$, and let $w \in V(C)$ be a neighbor of $z$ in $G$.
        Combining $P$, $xz$, $zw$, and a~spanning path of $C$ with endpoint $w$, we obtain a path in $G$ of order $(a+1)+1+(b-2)=2a= \pn(G)$.
        It follows that every neighbor of $y$ outside $V(P)$ belongs to $\{z\}\cup V(C)$.
        By the definition of layers, $y$ must be adjacent to $z$, and $z$ is the unique neighbor of $y$ outside of $V(P)$.
        A symmetric argument shows that $z$ is the unique neighbor of $x$ outside of $V(P)$.
        Finally, combining $P$ with edges $xz$ and $zy$, we obtain a cycle in $G$ of order $a+2$ in which $x$ and $y$ are not attachment vertices; thus this cycle has at most $a$ attachment vertices, and \cref{lem:attachment} gives the required $(a,b)$-partition of $G$.
    \end{proofclaim}

    \begin{figure}[tp]
      \centering
      \includegraphics{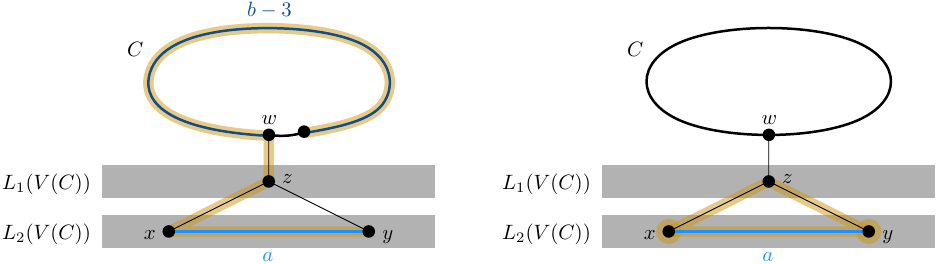}
      \caption{
      An illustration of the part of the proof of \cref{claim:b-2} where we construct an $(a,b)$-partition using \cref{lem:attachment}.
      On the left, we illustrate the argument showing what are the neighbors of $x$ and $y$ outside $P$.
      On the right, we illustrate the final cycle of order $a+2$ with at most $a$ attachments; the non-attachment vertices are highlighted.
      }
      \label{fig:no-b-2-cycle-2}
    \end{figure}

    The claim allows us to assume that $G$ has no cycle of order $b-2$.
    Fix a BFS-tree $T$ of $G$ rooted at any $s \in V(G)$.
    If $\pn(G[L_d(s)])\leq a$ for every positive integer $d$, then it suffices to partition $V(G)$ by the parity of depth in $T$, obtaining an \hbox{$(a,a)$-partition of $G$}, which is also an $(a,b)$-partition of $G$.
    Therefore, we may assume that there exists a positive layer with respect to $s$ inducing a subgraph of $G$ containing a path of order $a+1$.
    Let $Q=v_0\ldots v_{a}$ be such a path.
    Recall that $b-2 \leq a$ and $b\geq a\geq 3$.

    \begin{claim}\label{claim:long-between-consecutive}
        There exists $i \in \{0,\dots,b-3\}$ such that $\dist_T(v_i,v_{i+1}) \geq b$.
    \end{claim}

\begin{proofclaim}
    Suppose for a contradiction that for every ${i\in\{0,\ldots,b-3\}}$, we have $\dist_T(v_i,v_{i+1})<b$.
    Note that $\dist_T(v_i,v_{i+1}) \neq b-1$ for every $i \in \{0,\dots,b-3\}$, as otherwise, we obtain a cycle of order $b$ in $G$; it follows that $\dist_T(v_i,v_{i+1})\leq b-2$.
    Applying \cref{obs:ultrametric} to the subpath $v_0\ldots v_{b-2}$ of $Q$, we obtain
    \begin{equation}\max_{i,j \in \{0,\dots,b-2\}} \dist_T(v_i,v_j) \leq b-2\,\label{max-distance}
    \end{equation}
    Let $S$ be the set of ordered pairs $(i,j)$ of indices such that:
    \begin{enumerate}
        \item\label{item1} $0\leq i<j\leq b-2$, 
        \item\label{item2} $j-i\equiv b\pmod{2}$, and 
        \item\label{item3} $j-i+\dist_T(v_i,v_j)\geq b-2$. 
    \end{enumerate}
    The set $S$ is nonempty, since  the pair $(0,b-2)$ satisfies all three conditions.
    Choose a pair $(i,j)\in S$ such that $j-i$ is minimum.
    Let $k=j-i$ and $D=\dist_T(v_i,v_j)$.
    In particular, $k+D \geq b-2$.
    The subpaths of $T$ and $Q$ between $v_i$ and $v_j$ form a cycle $C$ of order $k+D$ in~$G$.
    Since $D$ is even and by condition \ref{item2}, the parity of $k+D$ is the same as that of $b$.
    Since $G$ has no cycle of order $b-2$ or $b$, we have $k+D = |V(C)| \geq b+2$.
    Since $D\leq b-2$ by \eqref{max-distance}, it follows that $k\geq 4$.

    Let $H$ be an auxiliary graph defined as the path $v_iv_{j-2}v_{i+2}v_j$.
    The two middle vertices may coincide (when $k = 4$), in which case we consider $H$ to be a path on three vertices.
    Recall that $\dist_T(v_i,v_j) = D$.
    \Cref{obs:ultrametric} implies that there exists a pair of distinct consecutive vertices $u$ and $u'$ among $v_i,v_{j-2},v_{i+2},v_j$ such that $\dist_T(u,u') \geq D$.
    Let $p,q\in\{i,j-2,i+2,j\}$ with $p<q$ be such that $\{u,u'\}=\{v_p,v_q\}$. Since $u$ and $u'$ are consecutive in $H$, we have $q-p\in\{k-2,k-4\}$.
    This implies that $q-p\equiv b\pmod{2}$, as well as 
    \[q-p + \dist_T(v_p,v_q) \geq k-4 + D \geq (b+2) - 4 = b-2\,.\]
    Hence, the pair $(p,q)$ satisfies all the properties \ref{item1}--\ref{item3} from the definition of the set $S$.
    However, $q-p<k = j-i$, which is a contradiction with the minimality of $j-i$. 
    This completes the proof of the claim.
\end{proofclaim}
    Fix $i \in \{0,\dots,b-3\}$ as stated in the claim, i.e.\ $\dist_T(v_i,v_{i+1}) \geq b$.
    The last part of the proof is illustrated in \cref{fig:wrap-up}.
    Let $d$ be the common depth in $T$ of the vertices of $Q$. 
    Let $R$ be the path obtained by replacing the edge $v_i v_{i+1}$ in $Q$ with the path between $v_i$ and $v_{i+1}$ in~$T$.
    Since $R$ has order $a+\dist_T(v_i,v_{i+1})$, we obtain \[a+b\geq \pn(G)\ge |V(R)| = a+\dist_T(v_i,v_{i+1})\ge a+b.\]
    Thus, equality holds throughout.
    In particular, $\dist_T(v_i,v_{i+1})=b$, and $R$ is a longest path in~$G$. 
    The endpoints of $R$ are $v_0$ and $v_a$. 
    Since $d\ge 1$, each of $v_0$ and $v_a$ has at least one neighbor outside $V(Q)$, namely its parent in $T$. 
    Since $R$ is a longest path in $G$, all the neighbors of each of $v_0$ and $v_a$ in $G$ lie in $V(R)$.
    Each of these neighbors either lies in $V(Q)$ or has depth $d-1$.
    In particular, since $R$ has at most two vertices with depth $d-1$, there are at most two vertices outside $V(Q)$ that are adjacent to $v_0$ or $v_a$ in~$G$.
    
    Assume first that there is only one such vertex, say $x$.
    Then, adding $x$ and the edges $v_0x$ and $xv_a$ to $Q$ gives a cycle $C$ of order $a+2$ in $G$. 
    Its vertices $v_0$ and $v_a$ have no neighbors outside $C$.
    Hence, $C$ has at most $a$ attachment vertices.
    Since $a+2\ge b$ and $a\le b$,    \cref{lem:attachment} yields an $(a,b)$-partition of $G$.
    
    Assume next that there are two distinct vertices $x$ and $y$ outside $V(Q)$ that are adjacent to $v_0$ and $v_a$ in $G$, respectively.
    Since the set $\{x,y\}$ is a subset of $V(R)$, it is equal to the set consisting of the parents of $v_i$ and $v_{i+1}$ in $T$.
    Hence, the subpath of $R$ between $x$ and $y$ has length $\dist_T(v_i,v_{i+1})-2=b-2$.
    Adding the edges $v_0x$ and $yv_a$ to this path gives a path of length $b$ all of whose internal vertices have depth less than $d$.
    Together with $Q$, this gives a cycle of order $a+b$. 
    This is a spanning cycle in $G$, since otherwise connectedness gives an edge from the cycle to a vertex outside of the cycle, and, in turn, a path of order $a+b+1$, contradicting $\pn(G)\le a+b$.
    In particular, $|V(G)| = a+b$ and an arbitrary partition into sets of sizes $a$ and $b$ is an $(a,b)$-partition of $G$.
    This completes the proof.
\end{proof}

    \begin{figure}[tp]
      \centering
      \includegraphics{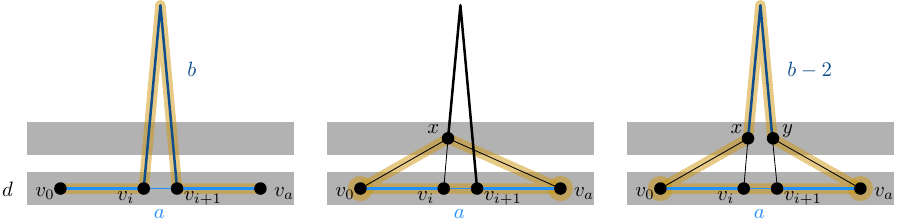}
      \caption{
      An illustration of the last part of the proof of \cref{thm:technical}.
      On the left, we illustrate the path $R$ of order $a+b$.
      In the middle, we illustrate the case where $v_0$ and $v_a$ have the same unique neighbor outside $V(Q)$, along with a cycle of order $a+2$ with at most $a$ attachment vertices.
      On the right, we illustrate the other case and the cycle of order $a+b$ that we find.
      }
      \label{fig:wrap-up}
    \end{figure}

\section*{AI declaration and acknowledgments}

The first author has discussed related problems with Kevin Hendrey, Robert Hickingbotham, Freddie Illingworth, and David Wood.
The second author proposed a related problem at the Structural Graph Theory Workshop on the Adriatic Coast taking place in Izola, Slovenia, in August 2026.
This resulted in an outcome incomparable to \Cref{thm:balanced}; see \cite{P5-free}.
The proof of \Cref{thm:balanced} was found by OpenAI's GPT-6.2 Sol, which had access to the notes related to~\cite{P5-free}. 
Most of the work on this manuscript took place at the Homonolo workshop in Nová Louka, Czech Republic, in December 2026.
The manuscript was written by the authors, who take full responsibility for the mathematical correctness of the presented arguments.

\bibliographystyle{plain}
\bibliography{bibliography}
\end{document}

%% file: style.macros.tex
\DeclarePairedDelimiter\ceil{\lceil}{\rceil}

\newcommand{\q}[1]{``#1''}
\newcommand{\defin}[1]{\emph{\textcolor{ForestGreen}{#1}}}

\DeclareMathOperator{\dist}{dist}

\let\le\leqslant
\let\ge\geqslant
\let\leq\leqslant
\let\geq\geqslant

\let\epsilon\varepsilon

\let\setminus\backslash

%% file: style.settings.tex
\crefformat{equation}{#2(#1)#3}
\crefformat{subsection}{Subsection #2#1#3}

\makeatletter
\def\thm@space@setup{
  \thm@preskip=4mm
  \thm@postskip=0mm
}
\makeatother

\algdef{SE}[DOWHILE]{Do}{doWhile}{\algorithmicdo}[1]{\algorithmicwhile\ #1}

\mdfdefinestyle{dontsplit}{
  hidealllines=true,
  nobreak=true,
  leftmargin=0pt,
  rightmargin=0pt,
  innerleftmargin=0pt,
  innerrightmargin=0pt,
}

\newmdtheoremenv[style=dontsplit]{theorem}{Theorem}
\newmdtheoremenv[style=dontsplit]{lemma}[theorem]{Lemma}
\newmdtheoremenv[style=dontsplit]{observation}[theorem]{Observation}
\newmdtheoremenv[style=dontsplit]{proposition}[theorem]{Proposition}
\newmdtheoremenv[style=dontsplit]{question}[theorem]{Question} 
\newmdtheoremenv[style=dontsplit]{corollary}[theorem]{Corollary} 
\newmdtheoremenv[style=dontsplit]{problem}[theorem]{Problem}
\newmdtheoremenv[style=dontsplit]{conjecture}[theorem]{Conjecture}

\newtheorem{longobservation}[theorem]{Observation}

\newtheorem*{problem*}{Problem}
\newtheorem*{conjecture*}{Conjecture}
\newtheorem*{ppc}{Path Partition Conjecture}
\newtheorem*{remark*}{Remark}
\newtheorem*{fact*}{Fact}
\newtheorem*{question*}{Question} 

\theoremstyle{remark}
\newmdtheoremenv[style=dontsplit]{claim}{Claim}[theorem]

\crefname{claim}{Claim}{Claims}

\newtheorem*{claim*}{Claim}

\newenvironment{proofclaim}[1][]
	{\vspace{-\topsep}\begin{proof}[Proof of the claim] }{\end{proof}}

\graphicspath{{figs/}}

\setlist[enumerate,1]{label=\textup{(\roman*)}}

\makeatletter
\newcommand{\myitem}[1]{%
\item[#1]\protected@edef\@currentlabel{#1}%
}
\makeatother

\makeatletter
\expandafter\patchcmd\csname\string\proof\endcsname
  {\topsep6\p@\@plus6\p@\relax}
  {\topsep0pt\relax}
  {}
  {\PackageError{mytemplate}{Could not adjust proof spacing}{}}
\makeatother